\documentclass[12pt]{amsart}
\usepackage{amsfonts,amsmath,amsthm,amscd,amssymb,latexsym,amsbsy,pb-diagram,caption,url}
\usepackage[space, noadjust]{cite}
\usepackage[mathscr]{eucal}
\usepackage[T1]{fontenc}
\usepackage{lmodern}
\usepackage[english]{babel}
\usepackage{xcolor}
\usepackage{tikz}
\usetikzlibrary{positioning}
\usepackage[hidelinks]{hyperref}

\usepackage{geometry}
\newtheorem{thm}{Theorem}[section]
\newtheorem{cor}[thm]{Corollary}
\newtheorem{lem}[thm]{Lemma}
\newtheorem{prop}[thm]{Proposition}

\newtheorem{con}[thm]{Conjecture}
\theoremstyle{definition}
\newtheorem{defn}[thm]{Definition}
\theoremstyle{remark}
\newtheorem{rem}[thm]{Remark}
\newtheorem{exa}[thm]{Example}
\numberwithin{equation}{section}

\newcommand{\Sp}[1]{\operatorname{Sp}(#1)}

\usepackage{tkz-euclide}
\begin{document}

\title[Minimum number of balls in finite metric spaces]{On the minimum number of balls in finite metric spaces}

\author{Evgeniy Petrov}

\address{Institute of Applied Mathematics and Mechanics of NAS of Ukraine,  Dobrovolskogo str. 1, 84100 Slovyansk, Ukraine}

\email{eugeniy.petrov@gmail.com}

\author{Igor Potapov}

\address{School of Computer Science and Informatics, University of Liverpool, Ashton Building, Liverpool, L69 3DR, UK}

\email{potapov@liverpool.ac.uk}



\begin{abstract}
Let $(X,d)$ be a finite metric space with $|X|=n$. Under the additional condition that the distances from each fixed point to all other points are pairwise distinct, we find the minimum number of balls in $(X,d)$ for every $n$. This gives a corrected and sharp form of the lower bound proposed in Conjecture~6.3 of~\cite{PK20}, even under a weaker hypothesis. The extremal sequence obtained in this paper is closely related to the sequences \texttt{A123753}, \texttt{A003314} and~\texttt{A070941} catalogued in the On-Line Encyclopedia of Integer Sequences~\cite{oeis}.
\end{abstract}

\maketitle

\section{Introduction} 
Families of balls provide a natural link between metric geometry,
topology, and combinatorics. Their covering and packing properties
underlie the classical theory of $\varepsilon$-entropy and
$\varepsilon$-capacity developed by Kolmogorov and
Tikhomirov~\cite{KT61}. Subsequent investigations have approached
coverings from several directions: Hoffmann-J{\o}rgensen~\cite{MR341556}
studied coverings by randomly placed balls, while Behrends and
Kadets~\cite{MR1880727} examined coverings by sequences of small
balls and characterised the Banach spaces possessing the small
ball property as precisely the finite-dimensional ones.
Dovgoshey and Martio~\cite{MR2429916} refined the Basic Covering
Theorem by relating the enlargement of balls required in covering
arguments to properties of the metric, including ultrametricity.
The topological behaviour of individual balls was investigated
by Singh and Narang~\cite{MR4333324}, who studied when taking
the closure of an open ball or the interior of a closed ball
produces the corresponding ball with the same centre and radius.
Intersection properties lead to another substantial line of
research. Aronszajn and Panitchpakdi~\cite{AP56} established
the connection between hyperconvexity and the extension of
nonexpansive mappings, and Miesch and Pav\'on~\cite{MR4649057}
developed this theory further, proving in particular that
$4$-hyperconvexity implies finite hyperconvexity for complete
metric spaces.

The combinatorial and order-theoretic structure of ball families
has also received considerable attention. Chepoi, Estellon, and
Vax\`es~\cite{CEV07} proved that planar graphs of diameter at most
$2R$ can be covered by a uniformly bounded number of balls of
radius $R$. Bousquet and Thomass\'e~\cite{BT15} extended this
direction by relating distance VC-dimension to packing and
hitting properties of families of balls. In finite ultrametric
spaces, the inclusion structure of balls admits a rooted-tree
representation. Dovgoshey~\cite{D19} characterised the families
of subsets that arise as the complete ball family of a finite
ultrametric space, and Petrov~\cite{P18} investigated the
relationships between weak similarities, ball-preserving
bijections, and isomorphisms of the associated trees and Hasse
diagrams. Formal balls, which retain centre and radius
information, provide a further order-theoretic approach to
metric spaces. They underpin the computational models of
Edalat and Heckmann~\cite{EH98}, the categorical treatment
of generalised metric spaces by Rutten~\cite{R98}, and the
completeness results for partial metric spaces obtained by
Romaguera and Valero~\cite{RV09}.

The enumerative study of balls in finite metric spaces goes
back to Soltan and Cheban~\cite{SC82}, who in 1982 investigated
the total number of distinct closed balls, with balls
identified whenever they coincide as subsets of the space.
Writing $K(X_n)$ for this number in an $n$-point metric
space, they established general estimates and further bounds
for particular classes of spaces. In particular, their
general bounds give
\[
n+1\leq K(X_n)\leq n(n-1),
\qquad n\geq3.
\]
Their work provides the direct historical starting point
for the counting problem considered here. The lower bound
is attained by equilateral spaces, whose balls consist
only of the singletons and the whole space. Requiring
different distances for distinct unordered pairs of
distinct points leads to a more restrictive extremal
problem. Within the framework of ordinal spaces, Keller
and Petrov~\cite{PK20} formulated a conjecture concerning
the minimum number of balls under this assumption.
The present paper continues this line of investigation
by determining the exact minimum for every number of
points under the weaker assumption that the distances from
each fixed point to all other points are pairwise distinct.
Our approach relates the inclusion structure of
the ball family to an extremal problem for rooted trees
and shows that the same minimum is obtained in the
corresponding class of semimetric and ordinal spaces.

Recall some necessary definitions. Let $X$ be a nonempty set. A mapping  $d\colon X\times X\to \mathbb{R}^+$, $\mathbb{R}^+=[0,\infty)$ is a \emph{metric} if for all $x,y,z \in X$ the following axioms hold:
\begin{itemize}
  \item [(i)] $(d(x,y)=0)\Leftrightarrow (x=y)$,
  \item [(ii)] $d(x,y)=d(y,x)$,
  \item [(iii)] $d(x,y)\leqslant d(x,z)+d(z,y)$.
\end{itemize}
The pair $(X,d)$ is called a \emph{metric space}. 
If only axioms (i) and (ii) hold then $d$ is called a \emph{semimetric}. A pair $(X,d)$, where  $d$  is a semimetric on $X$, is called a \emph{semimetric space}. Such spaces were first examined by Fr\'{e}chet in~\cite{Fr06}, where he called them ``classes (E)''. Later these spaces attracted the attention of many mathematicians ~\cite{Ch17,Ni27,Wi31,Fr37,PS22}.

An open ball of radius $r$ with center $x_0$ in a general (semi)metric  space $(X,d)$ is defined by
$$
B_r(x_0)=\{x\in X \colon d(x,x_0)<r\}
$$
and a closed ball by
$$
B_r[x_0]=\{x\in X \colon d(x,x_0)\leqslant r\}
$$
where $r>0$ is some positive real and $x_0\in X$. 
Note that if the set $X$ is finite, then the sets of open and closed balls in $(X,d)$ coincide. 

The concepts of ordinal space and a ball in it were introduced in~\cite{PK20}.
\begin{defn}\label{d2.3}
An ordinal space is an ordered triplet $(X,L,\delta)$, where $X$ is a nonempty set, $L$ is a linearly ordered set with minimal element $0$ and $\delta$ is a \textbf{surjective} mapping $\delta\colon X\times X \to L$ such that for any $x,y \in X$ the following two axioms hold:
\begin{itemize}
  \item [(i)] $\delta(x,y)=\delta(y,x)$;
  \item [(ii)] $(\delta(x,y)=0)\Leftrightarrow(x=y)$.
\end{itemize}
\end{defn}

\begin{rem}
Every (semi)metric space $(X,d)$ can be regarded as an ordinal
space by taking
\[
L=d(X\times X)\subseteq\mathbb R^+
\]
with the order inherited from $\mathbb R^+$ and setting
$\delta(x,y)=d(x,y)$. Then $\delta:X\times X\to L$ is surjective.
\end{rem}

The problem in defining balls in ordinal spaces is that it is not possible to refer to the real numbers as in the semimetric case. Therefore in~\cite{PK20} it was used the concept of a \emph{cut} in a linearly ordered set $S$ meaning that $S=A\cup B$ and each element in $A$ is less than each element in $B$. We use the designation $(A,B)$ for such a cut and call $A$ the initial segment of $S$ and $B$ the complementary final segment of $S$.

For an ordinal space $(X,L,\delta)$ with $c\in X$ we shall call the set $$\Sp{c}=\{\delta(c,x) \,  | \,  x\in X\}\subseteq L$$ the \emph{spectrum at the point} $c$.
\begin{defn}\label{d2.5}
Let $(X,L,\delta)$ be an ordinal space and
let $(A,B)$ be a cut of the set $\Sp{c}$, $c\in X$, with $A\neq\varnothing$.
The set
$$
B_c=B[c](A,B)=\{x\in X \, | \, \delta(c,x) \in A\}
$$
is called a \emph{ball} at the point $c$ corresponding to the cut $(A,B)$.
\end{defn}
Note that the concepts of open and closed balls were not introduced for ordinal spaces, see Remark 3.2 in~\cite{PK20} for details.

Below we denote by $\mathbf B_X$ the set of all balls in the metric, semimetric or ordinal space $X$.

Let  $(P,\leqslant)$ be a finite partially ordered set. The \emph{Hasse diagram} $\mathcal{H}(P)$ of the poset $(P,\leqslant)$ is a directed graph with the set of vertices $P$ and the set of arcs (directed edges) $A_P\subseteq P\times P$ such that the pair $\langle u,v \rangle$ belongs to $A_P$ if and only if $u\leqslant v$, $u\neq v$ and the implication
$$
(u\leqslant w\leqslant v)\Rightarrow (u=w \vee v=w)
$$
holds for every $w\in P$.

It is evident that for every metric, semimetric or ordinal space $X$ the set $\mathbf B_X$ can be considered as a poset $(\mathbf B_X,\subseteq)$ with the partial order defined by the relation of inclusion $\subseteq$.

Hasse diagrams are a very convenient tool for describing ball-structure of spaces. If node $C$ is a successor of $A$ in $\mathcal H(\mathbf B_X)$, then the ball $A\in \mathbf B_X$ is contained in $C\in \mathbf B_X$ and $A\neq C$. If additionally $C$ is a direct successor of $A$, then there is no ball between $A$ and $C$, i.e., the relation $A\subseteq B \subseteq C$ is impossible for any $B\in \mathbf B_X$ with $A\neq B \neq C$. Two balls $A$ and $C$ are incomparable precisely when neither $A\subseteq C$ nor $C\subseteq A$ holds.

In~\cite{PK20} it was formulated a conjecture about the minimum number of balls in finite ordinal spaces $(X,L,\delta)$. 

\begin{figure}[ht]
\begin{minipage}[c]{0.39\linewidth}
\centering
\begin{tikzpicture}[x=1.15cm,y=1.3cm,
  every node/.style={shape=rectangle, rounded corners,draw,align=center,inner sep=3pt}]
  \node (xr) at (0,2) {$X$};
  \node[draw=none,above=2mm of xr] {$\mathcal H(\mathbf B_X)$};
  \node (xab) at (-0.95,1) {$\{x_1,x_2\}$};
  \node (xbc) at (0.95,1) {$\{x_2,x_3\}$};
  \node (xa) at (-1.45,0) {$\{x_1\}$};
  \node (xb) at (0,0) {$\{x_2\}$};
  \node (xc) at (1.45,0) {$\{x_3\}$};
  \draw[>=latex,->] (xa)--(xab);
  \draw[>=latex,->] (xb)--(xab);
  \draw[>=latex,->] (xb)--(xbc);
  \draw[>=latex,->] (xc)--(xbc);
  \draw[>=latex,->] (xab)--(xr);
  \draw[>=latex,->] (xbc)--(xr);
\end{tikzpicture}
\end{minipage}
\hfill
\begin{minipage}[c]{0.59\linewidth}
\centering
\begin{tikzpicture}[x=1.22cm,y=1.3cm,
  every node/.style={shape=rectangle, rounded corners,draw,align=center,inner sep=3pt}]
  \node (yr) at (0,3) {$Y$};
  \node[draw=none,above=2mm of yr] {$\mathcal H(\mathbf B_Y)$};
  \node (yabc) at (-1.42,2) {$\{y_1,y_2,y_3\}$};
  \node (ybcd) at (1.42,2) {$\{y_2,y_3,y_4\}$};
  \node (yab) at (-2.0,1) {$\{y_1,y_2\}$};
  \node (ybc) at (0,1) {$\{y_2,y_3\}$};
  \node (ycd) at (2.0,1) {$\{y_3,y_4\}$};
  \node (ya) at (-2.55,0) {$\{y_1\}$};
  \node (yb) at (-0.85,0) {$\{y_2\}$};
  \node (yc) at (0.85,0) {$\{y_3\}$};
  \node (yd) at (2.55,0) {$\{y_4\}$};
  \draw[>=latex,->] (ya)--(yab);
  \draw[>=latex,->] (yb)--(yab);
  \draw[>=latex,->] (yb)--(ybc);
  \draw[>=latex,->] (yc)--(ybc);
  \draw[>=latex,->] (yc)--(ycd);
  \draw[>=latex,->] (yd)--(ycd);
  \draw[>=latex,->] (yab)--(yabc);
  \draw[>=latex,->] (ybc)--(yabc);
  \draw[>=latex,->] (ybc)--(ybcd);
  \draw[>=latex,->] (ycd)--(ybcd);
  \draw[>=latex,->] (yabc)--(yr);
  \draw[>=latex,->] (ybcd)--(yr);
\end{tikzpicture}
\end{minipage}
\caption{The Hasse diagrams $\mathcal H(\mathbf B_X)$, $\mathcal H(\mathbf B_Y)$ of the ordinal spaces  $(X,\delta_X)$, $(Y,\delta_Y)$  with $|X|=3$, $|Y|=4$.}
\label{f2}
\end{figure}
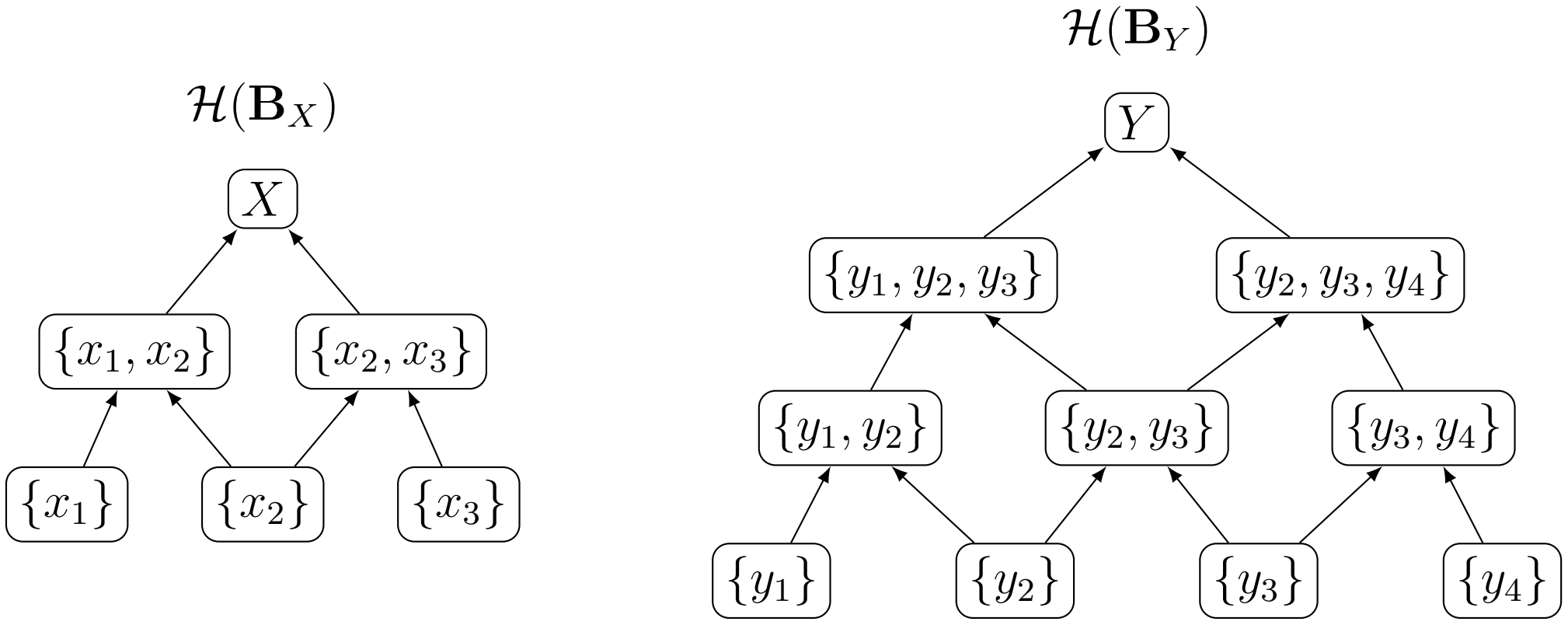

\begin{con}\label{cofin2}
Let $(X,\delta)$ be an ordinal space with $|X|=n$ and let $\delta(x,y)\neq \delta(z,w)$ for every different pairs of points $\{x,y\}\neq\{z,w\}$ with $x\neq y$, $z\neq w$. Then the following inequality holds:
\begin{equation}\label{e5.1}
\frac{n(n+1)}{2} \leqslant |\mathbf B_X|.
\end{equation}
Equality in~\textup{(\ref{e5.1})} holds if and only if the Hasse diagram $\mathcal H(\mathbf B_X)$ has a structure as depicted in Figure~\textup{\ref{f2}}.
\end{con}
A restriction on the coincidence of distances is essential for a nontrivial lower bound. Without any such restriction, we trivially obtain that the minimal number of balls is equal to $|X|+1$ if $|X|>1$.

\section{Minimum number of balls}
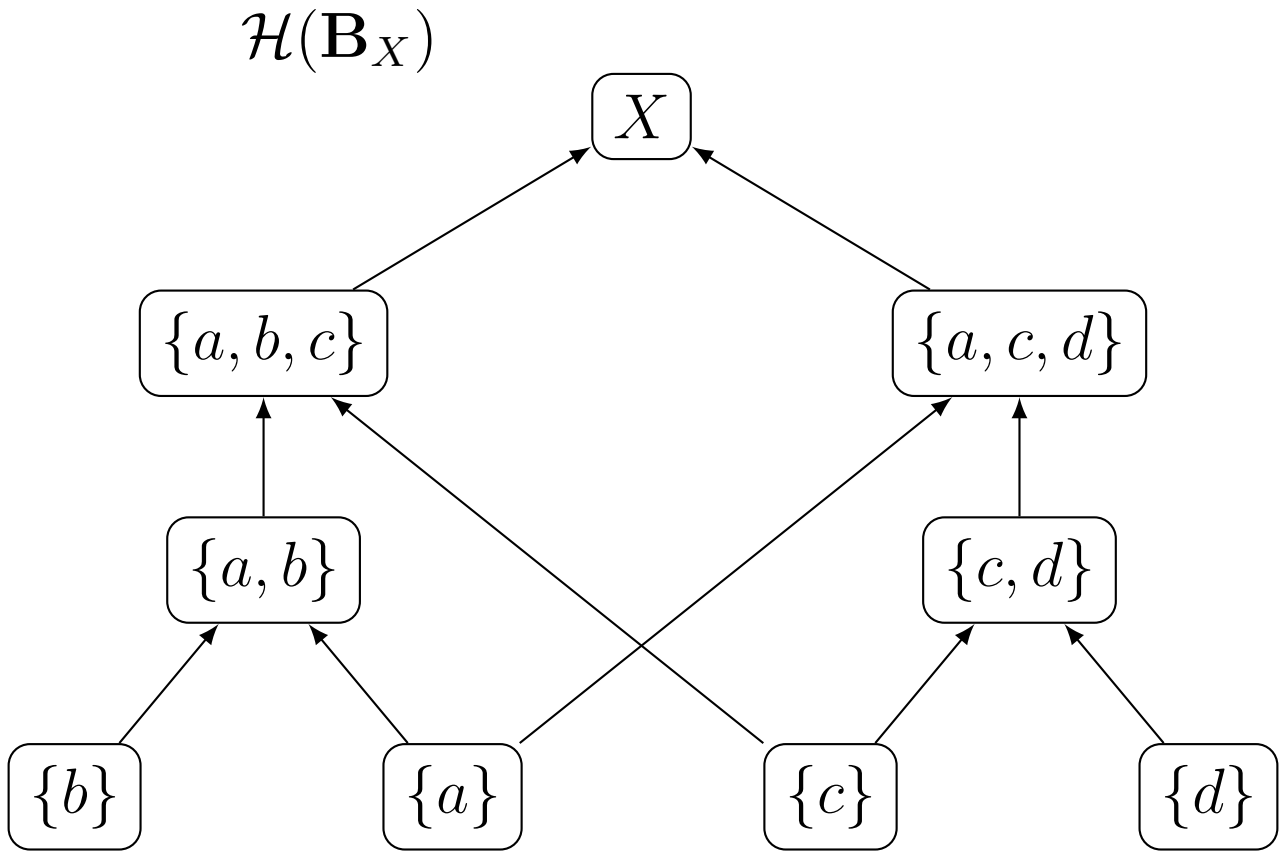
\begin{figure}[ht]
\begin{center}
\begin{tikzpicture}[sibling distance=5em,
  every node/.style = {shape=rectangle, rounded corners,
    draw, align=center}]
\tikzstyle{level 1}=[level distance=15mm,sibling distance=50mm]
\tikzstyle{level 2}=[level distance=15mm,sibling distance=25mm]

\draw (-2,0.5)node[draw=none] {$\mathcal H(\mathbf B_X)$};

   \node {$X$}
    child [>=latex, <-] {
        node (4) {$\{a,b,c\}$}
            child[>=latex, <-] { node{$\{a, b\}$}
                   child[>=latex, <-] { node {$\{b\}$} }
                    child [>=latex, <-]{ node(1) {$\{a\}$} }
            }
    }
    child[>=latex, <-] {
        node (2)  {$\{a, c, d\}$}
            child[>=latex, <-] { node {$\{c, d\}$}
                    child[>=latex, <-] { node(3) {$\{c\}$} }
                    child [>=latex, <-]{ node {$\{d\}$} }
            }
    };

        \draw[>=latex,->] (1)--(2);
        \draw[>=latex,->] (3)--(4);
\end{tikzpicture}
\end{center}
\caption{The Hasse diagram $\mathcal H(\mathbf B_X)$, of the metric space $(X,\rho)$, having minimum number of balls with $|X|=4$.}
\label{f3}
\end{figure}

Conjecture~\ref{cofin2} is not valid in general, even if the semimetric is assumed
to satisfy the triangle inequality, which is confirmed by the following example. 
\begin{exa}
Let $X=\{a,b,c,d\}$ and define $\rho$ by the following rule:
$\rho(a,b)=10$, $\rho(a,c)=12$, $\rho(a,d)=13$, $\rho(b,c)=14$, $\rho(b,d)=15$, $\rho(c,d)=11$. 
Thus, the six distances between distinct points are pairwise distinct.

Moreover, $\rho$ is actually a metric. Indeed, for any three pairwise
distinct points \(x,y,z\in X\),
\[
\rho(x,y)\leq 15<20\leq \rho(x,z)+\rho(z,y),
\]
so the triangle inequality is satisfied.

Let \(\mathbf B_X\) denote the family of all distinct balls of
$(X,\rho)$. Since, for a fixed center, a ball changes only when its
radius passes one of the distances from that center, all balls can be
listed explicitly. The balls centered at \(a\) are
 $\{a\}$, 
$\{a,b\}$, 
$\{a,b,c\}$, 
$X$;
the balls centered at \(b\) are
$\{b\}$, 
$\{a,b\}$, 
$\{a,b,c\}$, 
$X$;
the balls centered at \(c\) are
$\{c\}$, 
$\{c,d\}$, 
$\{a,c,d\}$, 
$X$;
and the balls centered at \(d\) are
$\{d\}$, 
$\{c,d\}$, 
$\{a,c,d\}$, 
$X$.
 
Consequently,
\[
\mathbf B_X
=
\bigl\{
\{a\},\{b\},\{c\},\{d\},
\{a,b\},\{c,d\},
\{a,b,c\},\{a,c,d\},X
\bigr\},
\]
and therefore
\[
|\mathbf B_X|=9.
\]
On the other hand, for \(n=4\),
\[
\frac{n(n+1)}2=\frac{4\cdot5}{2}=10.
\]
Hence
\[
|\mathbf B_X|=9
<
10=\frac{n(n+1)}2,
\]
which disproves the stated assertion.
The Hasse diagram of the ball family is shown in
Figure~\ref{f3}.
\end{exa}

\begin{lem}\label{lem0}
Let $T$ be a finite rooted tree with root $X$, and let
$s:V(T)\to\mathbb N$ satisfy
$s(v)=s(u)+1$
whenever $v$ is the parent of $u$.
Let $T_0$ be the rooted tree obtained from $T$ by suppressing
all non-root vertices having exactly one child.

Assume that $T_0$ has exactly $n$ leaves, that $s(u)=1$ for
every leaf $u$ of $T_0$, and that $s(X)=n$.
For an internal vertex $v$ of $T_0$, denote by $c(v)$ the
number of its children. Then
$$
|V(T)|-1
=
\sum_{v\in I(T_0)}(c(v)-1)s(v),
$$
where $I(T_0)$ denotes the set of internal vertices of $T_0$.
\end{lem}

\begin{proof}
Suppressing non-root vertices having exactly one child preserves
both the root and the leaf set.
If $n=1$, the assumptions $s(X)=1$ and $s(u)=1$ at the unique
leaf imply that $T$ consists of the single vertex $X$.
Both sides of the asserted identity are then zero.
Henceforth assume that $n\geq2$, so that $X$ is an internal
vertex of $T_0$.

Every edge $uv$ of $T_0$, where $v$ is the parent of $u$,
corresponds to a path from $u$ to $v$ in $T$.
Since $s$ increases by one along every edge directed towards
the root, this path has length
$
s(v)-s(u)$.
The root is retained, so the paths corresponding to the edges
of $T_0$ partition the edge set of $T$. Consequently,
$$
|V(T)|-1
=
|E(T)|
=
\sum_{uv\in E(T_0)}\bigl(s(v)-s(u)\bigr).
$$

We now regroup the terms according to the vertices of $T_0$.
Each internal vertex $v$ occurs as the upper endpoint once
for each of its $c(v)$ children, whereas every vertex other
than $X$ occurs exactly once as the lower endpoint. Hence
$$
\begin{aligned}
|V(T)|-1
&=
\sum_{v\in I(T_0)}c(v)s(v)
-
\sum_{u\in V(T_0)\setminus\{X\}}s(u)\\
&=
\sum_{v\in I(T_0)}(c(v)-1)s(v)
+s(X)
-\sum_{u\in L(T_0)}s(u),
\end{aligned}
$$
where $L(T_0)$ denotes the leaf set of $T_0$.
Finally, the assumptions give
$$
\sum_{u\in L(T_0)}s(u)=n=s(X).
$$
The last two terms therefore cancel, yielding
$$
|V(T)|-1
=
\sum_{v\in I(T_0)}(c(v)-1)s(v).
$$
\end{proof}

The next lemma concerns the minimum of the external path length
(the Sackin index) of rooted full binary trees.
The bound and the characterization of the minimizing trees are
known; see, for example, Fischer~\cite[Theorem~2]{Fischer21}.
We include a proof for completeness.

\begin{lem}\label{lem1}
Let $T_0$ be a finite rooted full binary tree with $n\geq1$
leaves, and put $m=\lceil\log_2 n\rceil$. Then
$$
\sum_{u\in L(T_0)}\operatorname{depth}_{T_0}(u)
\geq n(m+1)-2^m,
$$
with equality if and only if the depths of any two leaves
differ by at most one.

For $n\geq2$, every tree attaining equality has exactly
$2^m-n$ leaves at depth $m-1$ and $2n-2^m$ leaves at
depth $m$.

In particular, if $n=2^k$, where $k$ is a nonnegative
integer, then
$$
\sum_{u\in L(T_0)}\operatorname{depth}_{T_0}(u)\geq kn,
$$
with equality if and only if $T_0$ is a perfect binary
tree of height $k$.
\end{lem}
\begin{proof}
If $n=1$, then $T_0$ consists only of its root, and all
assertions are immediate. Henceforth assume that $n\geq2$.

For a rooted full binary tree $T$, write
$$
E^*(T)=\sum_{u\in L(T)}\operatorname{depth}_T(u).
$$
Choose a rooted full binary tree $T$ with $n$ leaves
minimising $E^*(T)$. Such a minimum exists because the set
of possible values of $E^*(T)$ is a nonempty set of
nonnegative integers.

We first show that the depths of any two leaves of $T$
differ by at most one. Suppose otherwise, and choose
leaves $u$ and $w$ of minimum depth $d$ and maximum
depth $D$, respectively. Then $D\geq d+2$.
The sibling $w'$ of $w$ must also be a leaf: otherwise,
it would have a descendant of depth greater than $D$.

Replace the two leaves $w,w'$ by their parent, which
becomes a leaf, and replace $u$ by an internal vertex
with two leaf children. The resulting tree $T'$ is
again a rooted full binary tree with $n$ leaves.
Only the contributions of these leaves change, so
$$
E^*(T')-E^*(T)
=
\bigl(2(d+1)+(D-1)\bigr)-(d+2D)
=
d-D+1<0.
$$
This contradicts the minimality of $T$. Thus every
minimising tree has leaf depths differing by at most one.

We now compute $E^*(S)$ for any rooted full binary tree
$S$ with $n$ leaves whose leaf depths differ by at most
one. Let $D$ be its maximum leaf depth, and let $a$ be
the number of leaves at depth $D-1$. The remaining
$n-a$ leaves have depth $D$.

For every finite rooted full binary tree $S$, Kraft's
equality holds:
$$
\sum_{u\in L(S)}2^{-\operatorname{depth}_S(u)}=1.
$$
Indeed, it holds for a tree consisting of a single
vertex, and joining two such trees to a new root
multiplies each of their contributions by $1/2$.
The general case follows by induction.

Consequently,
$$
a2^{-(D-1)}+(n-a)2^{-D}=1,
$$
and hence
$$
a=2^D-n,
\qquad
n-a=2n-2^D.
$$
Since $a\geq0$ and at least one leaf has depth $D$,
we obtain
$$
2^{D-1}<n\leq2^D.
$$
Therefore,
$$
D=\lceil\log_2 n\rceil=m.
$$
It follows that $S$ has exactly $2^m-n$ leaves at
depth $m-1$ and $2n-2^m$ leaves at depth $m$, giving
$$
\begin{aligned}
E^*(S)
&=(m-1)(2^m-n)+m(2n-2^m)\\
&=n(m+1)-2^m.
\end{aligned}
$$

Every minimising tree has leaf depths differing by
at most one, so the last expression is the minimum
possible external path length. Conversely, the same
calculation shows that every tree whose leaf depths
differ by at most one attains this minimum.
This proves the lower bound and the characterisation
of equality.

Finally, if $n=2^k$, then $m=k$ and the minimum equals
$$
n(k+1)-2^k=kn.
$$
In the equality case, the number of leaves at depth
$k-1$ is $2^k-n=0$, so every leaf has depth $k$.
Since $T_0$ is full binary, this means precisely that
$T_0$ is a perfect binary tree of height $k$.
Conversely, such a tree has $n$ leaves, each of depth
$k$, and therefore attains equality.
\end{proof}

\begin{lem}\label{lem4}
Let
\[
\beta(n)
=n\bigl(\lceil\log_2 n\rceil+1\bigr)
-2^{\lceil\log_2 n\rceil}+1,
\qquad n\geq 1.
\]
Then, for every $n\geq 2$,
\[
\beta(n)
=
\beta\!\left(\left\lfloor\frac n2\right\rfloor\right)
+
\beta\!\left(\left\lceil\frac n2\right\rceil\right)
+n-1.
\]
If one adopts the natural convention $\beta(0)=0$, then the identity
also holds for $n=1$.
\end{lem}

\begin{proof}
We consider separately the cases where $n$ is even and odd.

First suppose that $n=2k$. Put $r=\lceil\log_2 k\rceil$. Then
$\lceil\log_2(2k)\rceil=r+1$. Consequently,
\[
\begin{aligned}
\beta(2k)
&=2k(r+2)-2^{r+1}+1.
\end{aligned}
\]
On the other hand,
\[
\begin{aligned}
2\beta(k)+2k-1
&=2\left(k(r+1)-2^r+1\right)+2k-1\\
&=2k(r+2)-2^{r+1}+1\\
&=\beta(2k).
\end{aligned}
\]
Since
\[
\left\lfloor\frac{2k}{2}\right\rfloor
=
\left\lceil\frac{2k}{2}\right\rceil=k,
\]
the desired identity follows in the even case.

Now suppose that
$
n=2k+1$.
Set $r=\lceil\log_2(k+1)\rceil$. 
Then
\[
2^{r-1}<k+1\leq 2^r.
\]
Multiplying by $2$, we obtain
\[
2^r<2k+2\leq 2^{r+1}.
\]
Since $2^r$ and $2k+2$ are integers, the first inequality implies
$
2^r\leq 2k+1$.
Moreover, equality is impossible, because $2^r$ is even whereas
$2k+1$ is odd. Hence,
$
2^r<2k+1$.
Also, from
$
2k+2\leq 2^{r+1}
$
we immediately get
$
2k+1<2^{r+1}$.
Therefore
\[
2^r<2k+1<2^{r+1},
\]
and consequently
\[
\lceil\log_2(2k+1)\rceil=r+1.
\]
Hence,
\[
\beta(2k+1)
=(2k+1)(r+2)-2^{r+1}+1.
\]

It remains to compute $\beta(k)+\beta(k+1)$. 
Since \(k\) and \(2^{r-1}\) are integers, the inequality $2^{r-1}<k+1$ is equivalent to
$k\geqslant 2^{r-1}$. There are two possibilities.
If
$
k>2^{r-1}$,
then
\[
2^{r-1}<k<k+1\leq 2^r,
\]
and hence
\[
r-1<\log_2 k\leq r.
\]
Therefore
$
\lceil\log_2 k\rceil=r$.

On the other hand, if
$
k=2^{r-1}$,
then
$
\log_2 k=r-1$,
and consequently
$
\lceil\log_2 k\rceil=r-1$.

Suppose first that
$
k>2^{r-1}$.
Hence,
\[
\begin{aligned}
\beta(k)+\beta(k+1)+2k
&=
\left(k(r+1)-2^r+1\right)\\
&\quad+
\left((k+1)(r+1)-2^r+1\right)+2k\\
&=(2k+1)(r+1)+2k-2^{r+1}+2\\
&=(2k+1)(r+2)-2^{r+1}+1\\
&=\beta(2k+1).
\end{aligned}
\]

The only remaining possibility is $k=2^{r-1}$.
Since $2^r=2k$, we obtain
\[
\begin{aligned}
\beta(k)
&=kr-2^{r-1}+1
=kr-k+1,
\\
\beta(k+1)
&=(k+1)(r+1)-2^r+1\\
&=(k+1)(r+1)-2k+1.
\end{aligned}
\]
Thus,
$$
\begin{aligned}
\beta(k)+\beta(k+1)+2k
&=kr-k+1+(k+1)(r+1)-2k+1+2k\\
&=(2k+1)r+3\\
&=(2k+1)(r+2)-4k+1\\
&=(2k+1)(r+2)-2^{r+1}+1\\
&=\beta(2k+1).
\end{aligned}
$$

Therefore, since
\[
\left\lfloor\frac{2k+1}{2}\right\rfloor=k,
\qquad
\left\lceil\frac{2k+1}{2}\right\rceil=k+1,
\]
the required recurrence holds also in the odd case. Hence, for every $n\geq2$,
\[
\beta(n)
=
\beta\!\left(\left\lfloor\frac n2\right\rfloor\right)
+
\beta\!\left(\left\lceil\frac n2\right\rceil\right)
+n-1.
\]

Finally, if $\beta(0)=0$ is defined by convention, then for $n=1$,
\[
\beta(1)=1=\beta(0)+\beta(1)+1-1,
\]
so the same identity holds for $n=1$ as well.
\end{proof}

\begin{thm}\label{t1}
Let $(X,d)$ be a finite nonempty (semi)metric space with $|X|=n$, and suppose that
\[
d(x,y)\neq d(x,z)
\]
whenever $x,y,z\in X$ are pairwise distinct.
Then the minimum possible number of distinct balls in such a space is
\[
\beta(n)=n\bigl(\lceil\log_2 n\rceil+1\bigr)
          -2^{\lceil\log_2 n\rceil}+1.
\]

In particular,
\[
\beta(1),\beta(2),\beta(3),\ldots
=
1,3,6,9,13,17,21,25,30,35,\ldots .
\]
\end{thm}

\begin{proof} If $n=1$, then $\mathbf B_X=\{X\}$ and $\beta(1)=1$,
so the assertion is immediate. Henceforth assume that $n\geq2$.
Denote by $\mathbf B_X$ the family of all distinct balls in $(X,d)$.
By assumption, for every $x\in X$ the
$n-1$ numbers $d(x,y)$, $y\in X\setminus\{x\}$, are pairwise distinct. Consequently, the balls centered at $x$ form a
strict chain
\[
\{x\}=B_1(x)\subset B_2(x)\subset\cdots\subset B_n(x)=X,
\qquad |B_k(x)|=k.
\]
In particular, every ball $B\neq X$ has a one-point extension which is
again a ball:
\begin{equation}\label{eq:one-point-extension}
 B\subset B^{+},\qquad |B^{+}|=|B|+1.
\end{equation}

We first establish the lower bound.  For every $B\in\mathbf B_X$,
$B\neq X$, choose one ball $B^{+}$ satisfying
\eqref{eq:one-point-extension}, and draw an edge from $B$ to $B^{+}$. Let \(G\) be the resulting directed graph. Every vertex \(B\neq X\) has exactly one outgoing edge, and along each edge the cardinality increases by one. Hence, starting from any vertex and repeatedly following the unique outgoing edge, one eventually reaches \(X\). Thus the underlying graph of \(G\) is connected. Moreover, if \(N=|V(G)|\), then \(G\) has exactly \(N-1\) edges. Therefore \(G\) is a tree rooted at \(X\). Note that according to this construction the leaves of \(G\) need not all be singleton balls. However, every singleton ball is a leaf of \(G\).

Let \(T\) be the union of the paths in \(G\) joining the singleton balls \(\{x\}\), \(x\in X\), to the root \(X\). Then \(T\) is a rooted subtree of \(G\), and its leaves are precisely the \(n\) singleton balls, see Example~\ref{ex2}. In particular,
\[
V(T)\subseteq V(G)=\mathbf B_X,
\]
and hence
\begin{equation}\label{vb1}
|V(T)|\leqslant |\mathbf B_X|.
\end{equation}

For a vertex $v$ of $T$, let $B_v$ be the corresponding ball and put
$
s(v)=|B_v|$.
Let $\lambda(v)$ denote the number of singleton leaves lying below $v$.
Since every such singleton is contained in $B_v$, we have
\begin{equation}\label{eq:lambda}
 \lambda(v)\leq s(v).
\end{equation}
Moreover, $s(v)=1$ at every leaf and $s(X)=n$.

If $n\geq2$, the root $X$ has at least two children in $T$. Indeed, if a ball $B$ were its unique child, then every path from a singleton ball to $X$ would pass through $B$. Consequently, $\{x\}\subseteq B$ for every $x\in X$, which would imply $B=X$, a contradiction. Thus suppressing vertices having exactly one child preserves the root, as required in Lemma~\ref{lem0}.

Suppress now all vertices of $T$ having exactly one child, and denote
the resulting rooted tree by $T_0$, see Example~\ref{ex2}.  If $c(v)$ is the number of children
of an internal vertex $v$ of $T_0$, then $c(v)\geq2$. 
By Lemma~\ref{lem0} we have
\[
|V(T)|-1
 =\sum_{v\in I(T_0)}(c(v)-1)s(v),
\]
where $I(T_0)$ denotes the set of internal vertices of $T_0$.
By \eqref{eq:lambda},
\begin{equation}\label{eq:tree-lower}
 |V(T)|-1
 \geq
 \sum_{v\in I(T_0)}(c(v)-1)\lambda(v).
\end{equation}

Let us replace every vertex $v$ of $T_0$ having $r\geq3$ children
by a rooted full binary tree $T^*$ joining the same $r$ subtrees, and denote
the resulting binary tree by $T_1$. For vertices of $T_1$, define
$\lambda$ in the same way as before, namely as the number of
descendant singleton leaves. This agrees with the original
definition at every retained vertex.

The binary tree $T^*$ joining the $r$ subtrees has $r-1$ internal
vertices, each with at most $\lambda(v)$ descendant leaves.
Thus, its contribution does not exceed $(r-1)\lambda(v)$.
Consequently, \eqref{eq:tree-lower} yields
\begin{equation}\label{en2}
|V(T)|-1
\geq
\sum_{v\in I(T_0)}(c(v)-1)\lambda(v)
\geq
\sum_{w\in I(T_1)}\lambda(w).
\end{equation}

For a rooted binary tree, the quantity on the right-hand side of~\eqref{en2} is exactly the external path length, i.e., the sum of the depths of all leaves. 

Indeed, let the depth of a leaf $u$ in $T_1$ be the number of edges on the path from its root to $u$, and denote it by $\operatorname{depth}_{T_1}(u)$. In the sum on the right-hand side of~\eqref{en2} each internal vertex $w$ counts each leaf lying below it exactly once. If we now reverse the order of summation, then a fixed leaf $u$ is counted once for each internal vertex lying on the path from the root to $u$. The number of such internal vertices is precisely the depth of the leaf.

Therefore,
\begin{equation}\label{ed1}
\sum_{w\in I(T_1)}\lambda(w)
=
\sum_{u\in L(T_1)}\operatorname{depth}_{T_1}(u).
\end{equation}
The latter quantity is called the external path length of the binary tree.

Thus, the problem reduces to the following purely combinatorial question: what is the minimum possible sum of the depths of the $n$ leaves of a binary tree? According to Lemma~\ref{lem1} among rooted full binary trees with $n$ leaves this quantity is minimized by a rooted full binary tree whose leaf depths differ by at most one.  
Moreover, its external path length is 
\[
(m-1)(2^m-n)+m(2n-2^m)
   =n(m+1)-2^m.
\]
where $m=\lceil\log_2 n\rceil$. Consequently, by~(\ref{vb1}),~(\ref{en2}) and~(\ref{ed1}) 
\[
|\mathbf B_X|
 \geq |V(T)|
 \geq n(m+1)-2^m+1.
\]

It remains to show that this bound is sharp.  We construct the required
spaces recursively, with pairwise distinct distances corresponding
to distinct unordered pairs of distinct points at every step.
Clearly $\beta(1)=1$. Suppose $n\geq2$ and put
\[
p=\left\lfloor\frac n2\right\rfloor,
\qquad
q=\left\lceil\frac n2\right\rceil .
\]
Write
\[
X=A\sqcup C,
\qquad
A=\{a_1,\ldots,a_p\},
\qquad
C=\{c_1,\ldots,c_q\}.
\]
By induction, choose on $A$ and $C$ semimetrics attaining
$\beta(p)$ and $\beta(q)$ balls, respectively, in which the
distances corresponding to distinct unordered pairs of distinct
points are pairwise distinct.   Preserve the relative
orders of all distances inside $A$ and inside $C$, make every internal
distance smaller than every distance between $A$ and $C$, and order
the latter so that
\[
d(a_i,c_1)<d(a_i,c_2)<\cdots<d(a_i,c_q)
\]
for every $i$, and
\[
d(a_1,c_j)<d(a_2,c_j)<\cdots<d(a_p,c_j)
\]
for every $j$.  These requirements are compatible; for example, the
cross-distances may be ordered according to
\[
(i-1)q+j,\qquad 1\leq i\leq p,\quad 1\leq j\leq q.
\]
All distances can clearly be chosen distinct.  In fact, after fixing
their total order, one may assign them distinct values in the interval
$(1,2)$; the resulting semimetric is even a metric.

For a center $a_i\in A$, all points of $A$ enter the ball before any
point of $C$.  After the ball $A$ has been obtained, the remaining
balls are
\[
A\cup\{c_1\},\quad
A\cup\{c_1,c_2\},\quad\ldots,\quad
A\cup C=X.
\]
These balls are independent of the choice of $a_i$.  Similarly, for
every $c_j\in C$, after obtaining the ball $C$, the remaining balls are
\[
C\cup\{a_1\},\quad
C\cup\{a_1,a_2\},\quad\ldots,\quad
C\cup A=X.
\]
The two displayed families have only the ball $X$ in common.
Consequently,
\[
|\mathbf B_X|
 =\beta(p)+\beta(q)+p+q-1
 =\beta(p)+\beta(q)+n-1.
\]
By Lemma~\ref{lem4} we have $|\mathbf B_X|=\beta(n)$.

Thus, the lower bound is attained, which completes the proof.
\end{proof}

\begin{rem}\label{rem:weaker-condition}
The assumption of Theorem~\ref{t1} is weaker than that of
Conjecture~\ref{cofin2}: distances corresponding to disjoint
unordered pairs of points may coincide. In particular, the case
where all distances corresponding to distinct unordered pairs of
distinct points are pairwise distinct is a special case of the
theorem, and the minimum remains $\beta(n)$, since the construction
in its proof satisfies this stronger condition.

Theorem~\ref{t1} also applies to finite ordinal spaces under
the analogous condition that $\delta(x,y)\neq\delta(x,z)$
whenever $x,y,z$ are pairwise distinct. For $n=1$ the assertion
is immediate. Otherwise, if
$L=\{0,\ell_1,\ldots,\ell_M\}$ with
$0<\ell_1<\cdots<\ell_M$, assign the value
$1+i/(M+1)$ to each positive ordinal distance $\ell_i$
and retain the value $0$ on the diagonal. The resulting
metric preserves the order of all distances and hence the
family of balls. Conversely, a finite metric space can be
regarded as an ordinal space, as noted above. Consequently,
the same minimum is attained in the class of finite ordinal
spaces.
\end{rem}

\begin{exa}\label{ex2}
Let us construct an example of a space such that considering the proof of Theorem~\ref{t1} for this space we have $G\neq T$ and $T_1\neq T_0$.

Let $X=\{x_1,x_2,x_3,x_4\}$ and define $d$ by
$$
\bigl(d(x_i,x_j)\bigr)_{i,j=1}^{4}
=
\begin{pmatrix}
0    & 1.01 & 1.05 & 1.04\\
1.01 & 0    & 1.02 & 1.06\\
1.05 & 1.02 & 0    & 1.03\\
1.04 & 1.06 & 1.03 & 0
\end{pmatrix}.
$$
The distances corresponding to distinct unordered pairs are
pairwise distinct. Since all non-zero distances lie in $(1,2)$,
the triangle inequality holds, so $d$ is a metric.

The chains of balls centred at $x_1,x_2,x_3,x_4$, respectively, are
$$
\begin{aligned}
\{x_1\}&\subset\{x_1,x_2\}
       \subset\{x_1,x_2,x_4\}\subset X,\\
\{x_2\}&\subset\{x_1,x_2\}
       \subset\{x_1,x_2,x_3\}\subset X,\\
\{x_3\}&\subset\{x_2,x_3\}
       \subset\{x_2,x_3,x_4\}\subset X,\\
\{x_4\}&\subset\{x_3,x_4\}
       \subset\{x_1,x_3,x_4\}\subset X.
\end{aligned}
$$
Thus, $\mathbf B_X$ consists of four singleton balls, three
two-point balls, all four three-point subsets of $X$, and $X$.
In particular,
$
|\mathbf B_X|=4+3+4+1=12$.

Choose the one-point extensions as shown in
Figure~\ref{fig:G-four-trees}, with every arrow directed
from a ball to its chosen extension. 

\tikzset{
    fourtrees/.style={
        level distance=14mm,
        every node/.style={
            draw,
            rounded corners,
            rectangle,
            align=center,
            inner sep=3pt,
            font=\small
        },
        edge from parent/.style={draw,latex-}
    }
}

\begin{figure}[ht]
\centering
\begin{tikzpicture}[
    fourtrees,
    level 1/.style={sibling distance=31mm},
    level 3/.style={sibling distance=17mm}
]
\node {$X$}
    child {
        node {$\{x_1,x_2,x_3\}$}
        child {
            node {$\{x_1,x_2\}$}
            child {node {$\{x_1\}$}}
            child {node {$\{x_2\}$}}
        }
    }
    child {
        node {$\{x_2,x_3,x_4\}$}
        child {
            node {$\{x_2,x_3\}$}
            child {node {$\{x_3\}$}}
        }
    }
    child {
        node {$\{x_1,x_3,x_4\}$}
        child {
            node {$\{x_3,x_4\}$}
            child {node {$\{x_4\}$}}
        }
    }
    child[edge from parent/.style={draw,dashed,latex-}] {
        node[dashed] {$\{x_1,x_2,x_4\}$}
    };
\end{tikzpicture}
\caption{The tree $G$. The dashed vertex is a non-singleton leaf.}
\label{fig:G-four-trees}
\end{figure}
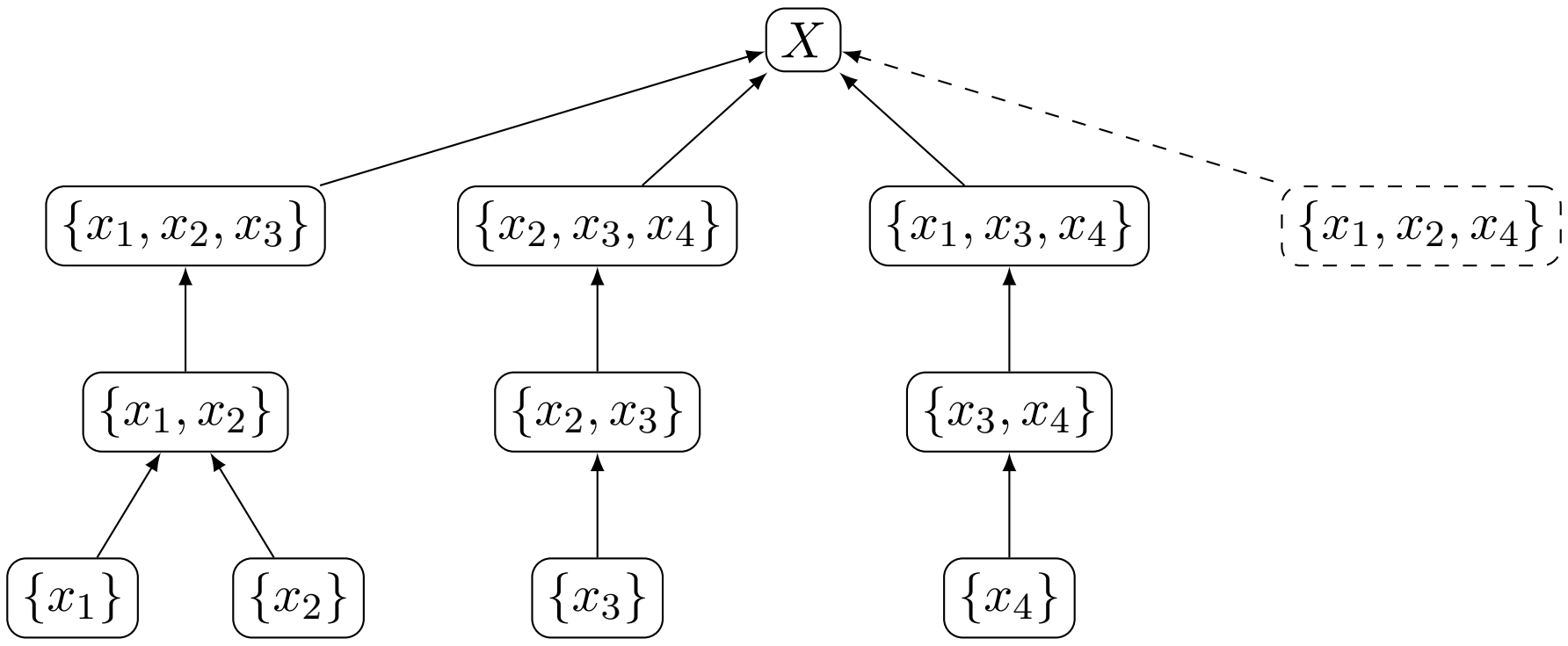

The ball $\{x_1,x_2,x_4\}$ has no children in $G$ and lies
on none of the paths from singleton balls to $X$.
Every other vertex lies on at least one such path. Therefore,
$T$ is obtained by deleting this vertex and its incident edge:
$$
V(T)=V(G)\setminus\bigl\{\{x_1,x_2,x_4\}\bigr\},
\qquad
|V(T)|=11<12=|V(G)|.
$$
In particular, $G\neq T$.
The resulting subtree $T$ is shown in
Figure~\ref{fig:T-four-trees}.

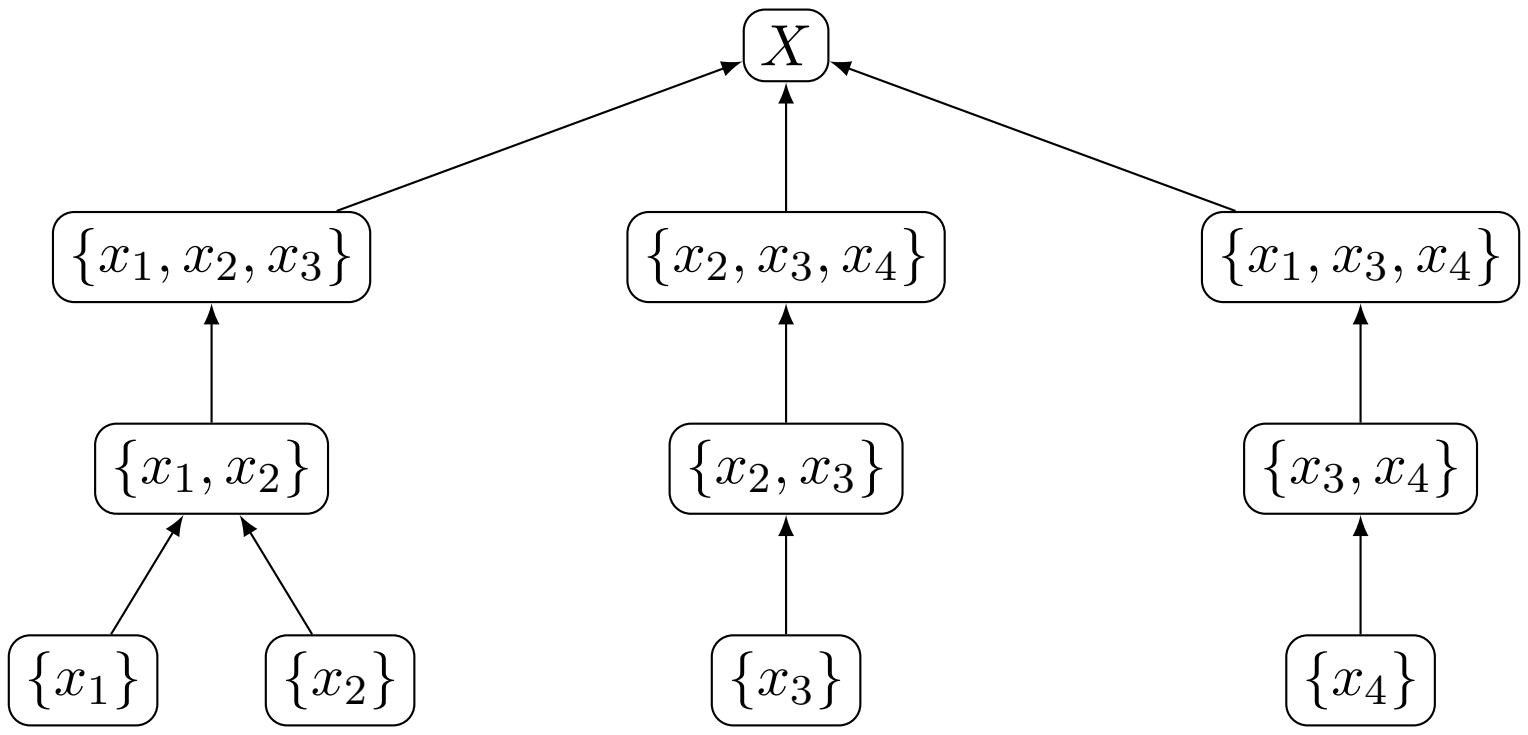
\begin{figure}[ht]
\centering
\begin{tikzpicture}[
    fourtrees,
    level 1/.style={sibling distance=38mm},
    level 3/.style={sibling distance=17mm}
]
\node {$X$}
    child {
        node {$\{x_1,x_2,x_3\}$}
        child {
            node {$\{x_1,x_2\}$}
            child {node {$\{x_1\}$}}
            child {node {$\{x_2\}$}}
        }
    }
    child {
        node {$\{x_2,x_3,x_4\}$}
        child {
            node {$\{x_2,x_3\}$}
            child {node {$\{x_3\}$}}
        }
    }
    child {
        node {$\{x_1,x_3,x_4\}$}
        child {
            node {$\{x_3,x_4\}$}
            child {node {$\{x_4\}$}}
        }
    };
\end{tikzpicture}
\caption{The subtree $T$ consisting of the paths from singleton
balls to $X$.}
\label{fig:T-four-trees}
\end{figure}

The vertices of $T$ having exactly one child are
$$
\{x_1,x_2,x_3\},\quad
\{x_2,x_3,x_4\},\quad
\{x_1,x_3,x_4\},\quad
\{x_2,x_3\},\quad
\{x_3,x_4\}.
$$
Suppressing them gives the tree $T_0$ shown on the left
of Figure~\ref{fig:T0T1-four-trees}.

We now describe explicitly the connecting tree $T^*$ used
to replace the branching at $X$. It is a rooted full binary
tree with $r=3$ leaves and $r-1=2$ internal vertices.
We retain the root label $X$ and denote the other internal
vertex by $w$. Its three leaves are labelled
$\{x_1,x_2\}$, $\{x_3\}$ and $\{x_4\}$, and serve as
attachment points for the three original subtrees, Figure~\ref{fig:Tstar-four-trees}.

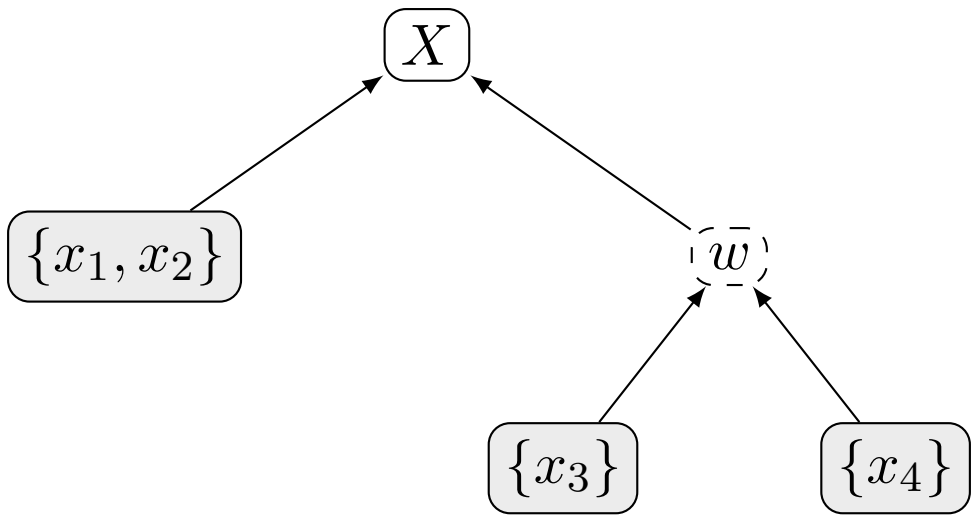
\begin{figure}[ht]
\centering
\begin{tikzpicture}[
    fourtrees,
    level 1/.style={sibling distance=40mm},
    level 2/.style={sibling distance=22mm}
]
\node {$X$}
    child {
        node[fill=gray!15] {$\{x_1,x_2\}$}
    }
    child {
        node[dashed] {$w$}
        child {node[fill=gray!15] {$\{x_3\}$}}
        child {node[fill=gray!15] {$\{x_4\}$}}
    };
\end{tikzpicture}
\caption{The connecting full binary tree $T^*$.}
\label{fig:Tstar-four-trees}
\end{figure}

Identify each leaf of $T^*$ with the root of the corresponding
original subtree. In particular, attach the two singleton
children $\{x_1\}$ and $\{x_2\}$ below $\{x_1,x_2\}$.
This produces $T_1$, shown on the right of
Figure~\ref{fig:T0T1-four-trees}.

\begin{figure}[ht]
\centering
\begin{minipage}{0.49\linewidth}
\centering
$T_0$\par\smallskip
\begin{tikzpicture}[
    fourtrees,
    level 1/.style={sibling distance=23mm},
    level 2/.style={sibling distance=16mm}
]
\node {$X$}
    child {
        node {$\{x_1,x_2\}$}
        child {node {$\{x_1\}$}}
        child {node {$\{x_2\}$}}
    }
    child {node {$\{x_3\}$}}
    child {node {$\{x_4\}$}};
\end{tikzpicture}
\end{minipage}
\hfill
\begin{minipage}{0.49\linewidth}
\centering
$T_1$\par\smallskip
\begin{tikzpicture}[
    fourtrees,
    level 1/.style={sibling distance=32mm},
    level 2/.style={sibling distance=16mm}
]
\node {$X$}
    child {
        node {$\{x_1,x_2\}$}
        child {node {$\{x_1\}$}}
        child {node {$\{x_2\}$}}
    }
    child {
        node[dashed] {$w$}
        child {node {$\{x_3\}$}}
        child {node {$\{x_4\}$}}
    };
\end{tikzpicture}
\end{minipage}
\caption{The tree $T_0$ and its binary refinement $T_1$,
obtained by joining the same three subtrees using $T^*$.}
\label{fig:T0T1-four-trees}
\end{figure}
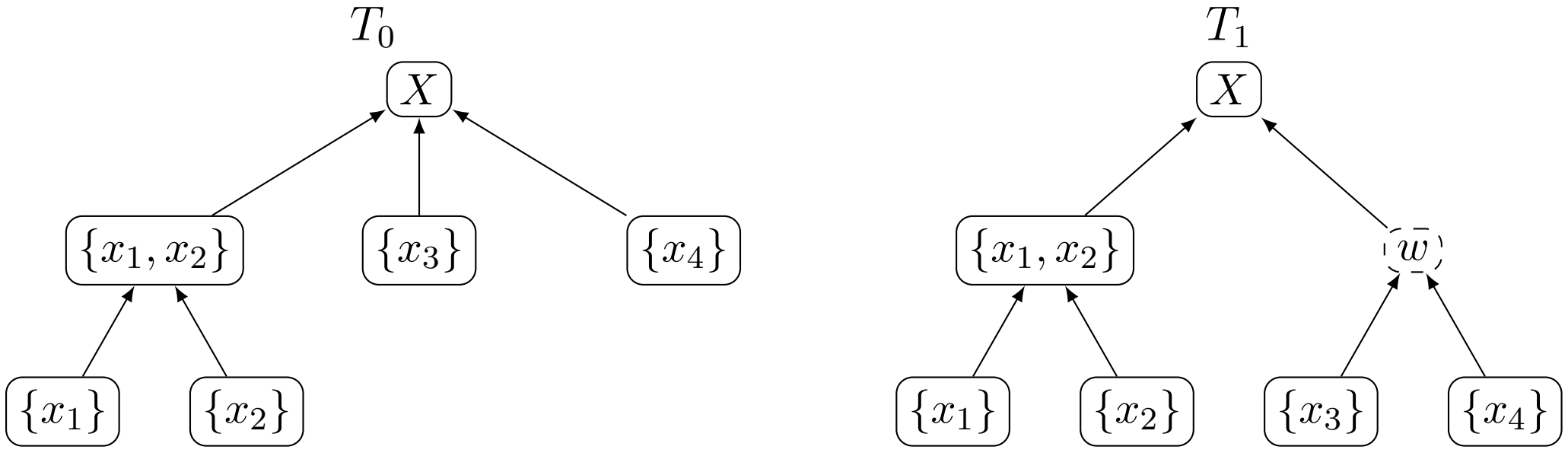
\end{exa}

\begin{cor}\label{cor:power-of-two}
Let $(X,d)$ be a finite nonempty (semi)metric space such that
$d(x,y)\neq d(x,z)$ whenever $x,y,z\in X$ are pairwise distinct,
and let $|X|=n$.
Fix any choice of the one-point extensions and binary refinements
in the proof of Theorem~\ref{t1}. Then $|\mathbf B_X|=\beta(n)$ if and only if
the corresponding trees satisfy the following conditions:
\begin{enumerate}
\item $G=T$.
\item $T_1=T_0$.
\item $s(v)=\lambda(v)$ for every $v\in V(T_0)$.
\item The depths of any two leaves of $T_0$ differ by at most one.
\end{enumerate}
In the equality case, with $m=\lceil\log_2 n\rceil$ and $n\geq2$,
the tree $T_0$ has exactly $2^m-n$ leaves at depth $m-1$
and $2n-2^m$ leaves at depth $m$.

In particular, if $n=2^k$, where $k$ is a nonnegative integer,
then the minimum possible number of distinct balls is
$$
\beta(2^k)=k2^k+1=n\log_2 n+1.
$$
If $(X,d)$ attains this minimum, then $T_0$ is a perfect binary
tree of height $k$, i.e., every internal vertex has exactly two
children, and all leaves have depth $k$.
\end{cor}

\begin{proof}
The case $n=1$ is immediate, since all four trees consist of a
single vertex. Suppose that $n\geq2$ and
$|\mathbf B_X|=\beta(n)$.
Using the notation and inequalities of the main proof, we obtain
$$
\beta(n)-1=|\mathbf B_X|-1
\geq |V(T)|-1
=\sum_{v\in I(T_0)}(c(v)-1)s(v)
$$
$$
\geq\sum_{v\in I(T_0)}(c(v)-1)\lambda(v)
\geq\sum_{w\in I(T_1)}\lambda(w)
=\sum_{u\in L(T_1)}\operatorname{depth}_{T_1}(u)
\geq \beta(n)-1.
$$
Thus, every inequality is an equality. In particular, the equality
$|\mathbf B_X|-1 = |V(T)|-1$ gives $V(T)=\mathbf B_X=V(G)$, and hence $T=G$.
Since $c(v)-1>0$ at every internal vertex of $T_0$, the equality
$$
\sum_{v\in I(T_0)}(c(v)-1)s(v)
=\sum_{v\in I(T_0)}(c(v)-1)\lambda(v)
$$
implies
$s(v)=\lambda(v)$ for every $v\in V(T_0)$, where the equality at leaves follows from $s(v)=\lambda(v)=1$.

We next show that $T_0$ is already binary. If a vertex $v$ had
$r\geq3$ children, the rooted full binary tree $T^*$ joining its $r$
subtrees would have $r-1$ internal vertices. Only its root would
have all $\lambda(v)$ original descendant leaves; every other
internal vertex would have strictly fewer. Its contribution
would therefore be strictly less than $(r-1)\lambda(v)$.
This contradicts the equality
$$
\sum_{v\in I(T_0)}(c(v)-1)\lambda(v)
=\sum_{w\in I(T_1)}\lambda(w).
$$
Consequently, no replacement occurs,
and $T_1=T_0$.

Finally, equality throughout the preceding chain gives
\[
\sum_{u\in L(T_1)}\operatorname{depth}_{T_1}(u)=\beta(n)-1.
\]
Since $T_1=T_0$, Lemma~\ref{lem1} implies that the depths of the
leaves of $T_0$ differ by at most one. It also gives the asserted
numbers of leaves at each of the two depths.

Conversely, suppose that conditions (1)--(4) hold.
Since $G=T$ and $T_0=T_1$ is full binary, Lemma~\ref{lem0}
and condition (3) yield
\[
\begin{aligned}
|\mathbf B_X|-1
&=|V(T)|-1=\sum_{v\in I(T_0)}s(v)\\
&=\sum_{v\in I(T_0)}\lambda(v)
=\sum_{u\in L(T_0)}\operatorname{depth}_{T_0}(u).
\end{aligned}
\]
By condition (4) and Lemma~\ref{lem1}, the last sum equals
$\beta(n)-1$. Hence $|\mathbf B_X|=\beta(n)$.

Substituting $n=2^k$ into the formula of the main theorem gives
$$
\beta(2^k)=2^k(k+1)-2^k+1=k2^k+1.
$$
Sharpness follows from the same theorem.
If the minimum is attained, then $T_0$ is a perfect binary
tree of height $k$ by Lemma~\ref{lem1}.
\end{proof}

\begin{prop}\label{p2}
For every positive integer $n$, the following identity holds:
\[
n\bigl(\lceil\log_2 n\rceil+1\bigr)
-2^{\lceil\log_2 n\rceil}+1
=
n+\sum_{k=2}^{n}\lceil\log_2 k\rceil.
\]
\end{prop}

\begin{proof}
For $n=1$, the sum on the right-hand side is empty, and both sides
are equal to $1$.

Suppose now that $n\geq 2$, and put
$
m=\lceil\log_2 n\rceil$.
Then
\[
2^{m-1}<n\leq 2^m.
\]
For each $j\in\{1,\ldots,m-1\}$, the equality
$
\lceil\log_2 k\rceil=j
$
holds precisely for the integers
\[
2^{j-1}<k\leq 2^j.
\]
There are exactly $2^{j-1}$ such integers. For $j=m$, the equality
$\lceil\log_2 k\rceil=m$ holds for
\[
2^{m-1}<k\leq n,
\]
and hence for exactly $n-2^{m-1}$ integers. Therefore,
\[
\sum_{k=2}^{n}\lceil\log_2 k\rceil
=
\sum_{j=1}^{m-1}j\,2^{j-1}
+
m\bigl(n-2^{m-1}\bigr).
\]

We use the elementary identity
\[
\sum_{j=1}^{q}j\,2^{j-1}
=
(q-1)2^q+1,
\qquad q\geq 1.
\]
Taking $q=m-1$, we obtain
\[
\sum_{j=1}^{m-1}j\,2^{j-1}
=
(m-2)2^{m-1}+1.
\]
The same formula remains valid when $m=1$, since the corresponding
sum is empty. Consequently,
\begin{align*}
\sum_{k=2}^{n}\lceil\log_2 k\rceil
=(m-2)2^{m-1}+1
  +m\bigl(n-2^{m-1}\bigr)
=mn-2^m+1.
\end{align*}
Adding $n$ to both sides gives
\[
n+\sum_{k=2}^{n}\lceil\log_2 k\rceil
=
n(m+1)-2^m+1.
\]
Finally, substituting $m=\lceil\log_2 n\rceil$ yields
\[
n+\sum_{k=2}^{n}\lceil\log_2 k\rceil
=
n\bigl(\lceil\log_2 n\rceil+1\bigr)
-2^{\lceil\log_2 n\rceil}+1,
\]
which proves the assertion.
\end{proof}

\section{Concluding remarks}

By Proposition~\ref{p2}, we have
\[
\beta(n)=n+\sum_{k=2}^{n}\lceil\log_2 k\rceil
\leq n+\sum_{k=2}^{n}(k-1)
=\frac{n(n+1)}{2}.
\]
Since $\lceil\log_2 k\rceil=k-1$ for $k=2,3$
and $\lceil\log_2 k\rceil<k-1$ for $k\geq4$,
equality holds if and only if $1\leq n\leq3$.
Thus, Conjecture~6.3 of~\cite{PK20} fails for every $n\geq4$.
Theorem~\ref{t1} gives the sharp lower bound under a weaker
assumption. Moreover, the equality case is characterized in
Corollary~\ref{cor:power-of-two}.

The extremal sequence obtained in this paper is closely related to
several sequences catalogued in the On-Line Encyclopedia of Integer
Sequences~\cite{oeis}. Let $(a(k))_{k\geqslant 0}$ denote sequence
\texttt{A123753}, and let $(e(n))_{n\geqslant 1}$ denote sequence
\texttt{A003314}. Then
\[
a(k)=\beta(k+1)
\qquad\text{and}\qquad
e(n)=\beta(n)-1.
\]
Equivalently,
\[
\beta(n)=a(n-1)=e(n)+1.
\]
Moreover, \texttt{A123753} is the sequence of partial sums of
\texttt{A070941}, whose $k$th term is
$
1+\left\lceil\log_2(k+1)\right\rceil$.
Consequently,
\[
\beta(n)
=\sum_{k=0}^{n-1}
 \left(1+\left\lceil\log_2(k+1)\right\rceil\right)
=n+\sum_{k=2}^{n}\left\lceil\log_2 k\right\rceil,
\]
see Proposition~\ref{p2}.

This coincidence is structural rather than merely numerical.
Sequence \texttt{A003314} describes the minimum external path length
of a rooted full binary tree with $n$ leaves, which is precisely the
tree-theoretic quantity arising in our proof. The additional unit in
$\beta(n)=e(n)+1$ accounts for the root, corresponding to the ball
$X$. Thus, the present result provides a natural metric-geometric
interpretation of these classical integer sequences in terms of the
minimum number of distinct balls in a finite semimetric space satisfying the condition of Theorem~\ref{t1}.

\medskip

\textbf{Acknowledgements.} This paper was written with the support of the INI-LMS Rebuild Ukraine scheme at the University of Liverpool.

\end{document}